\documentclass[11pt]{article}
\usepackage[a4paper,margin=0.88in]{geometry}
\usepackage{amsmath,amssymb,amsthm,mathtools,bm}
\usepackage{graphicx,booktabs,enumitem,microtype,array}
\usepackage{placeins,float}
\usepackage{needspace}
\usepackage{tikz}
\usepackage{pgfplots}
\usetikzlibrary{arrows.meta,positioning,matrix,calc}
\pgfplotsset{compat=1.18}
\usepackage[numbers,sort&compress]{natbib}
\usepackage[colorlinks=true,allcolors=blue]{hyperref}
\usepackage[capitalize,noabbrev]{cleveref}
\DeclareMathOperator{\HF}{HF}
\DeclareMathOperator{\rank}{rank}
\newcommand{\R}{\mathbb R}

\newcommand{\BSS}{\mathcal R_\bullet/\mathcal J_\bullet}

\newtheorem{theorem}{Theorem}[section]
\newtheorem{proposition}[theorem]{Proposition}
\newtheorem{lemma}[theorem]{Lemma}
\newtheorem{corollary}[theorem]{Corollary}
\theoremstyle{definition}
\newtheorem{definition}[theorem]{Definition}

\theoremstyle{remark}
\newtheorem{remark}[theorem]{Remark}

\title{Bivariate Splines with Two Meeting Totally Interior Edges\\[-2pt]\large A homological presentation and an exact Hilbert-function criterion}
\author{Yicheng Xiao\\[-2pt]\footnotesize School of Mathematical Sciences, University of Science and Technology of China, Hefei 230026, Anhui, China\\[-2pt]\scriptsize \href{mailto:xyc2019p@mail.ustc.edu.cn}{xyc2019p@mail.ustc.edu.cn}}
\date{}
\begin{document}
\maketitle
\begin{abstract}
We study a planar triangulated disk with exactly two totally interior edges meeting at one interior vertex. The Billera--Schenck--Stillman (BSS) complex converts the dimension problem for bivariate splines into the computation of a graded first homology module with finite-dimensional degree pieces. For one totally interior edge, DiPasquale and Yuan identify this module with a quotient by the sum of two colon ideals and obtain an explicit Hilbert-function formula. With two meeting edges, local syzygies at the common vertex can involve both edge generators. Because every other interior edge has at most one interior endpoint, a direct cokernel reduction gives the two-generator presentation of the correction module. Hence the dimension is the Schumaker lower bound plus the Hilbert function of the resulting quotient. Under an explicit syzygetic separation condition the module splits and the two one-edge contributions add. In the coupled case an exact Macaulay-matrix rank, equivalently a determinantal condition, computes the correction. Rational examples and a reproducible exact smoothing-cofactor benchmark illustrate the criteria. The presentation is unconditional for the stated two-edge incidence pattern and is not asserted for triangulations with additional totally interior edges.
\end{abstract}

\section{Introduction}
Let $K$ be a finite straight-line triangulation of a polygonal disk and let $p$ be a legal realization of its vertices in $\R^2$. For $r,d\geq0$, the spline space $S_d^r(K,p)$ consists of functions that are polynomial of degree at most $d$ on each triangle and whose traces agree through order $r$ across every interior edge. The classical Schumaker theory gives a local lower bound $L(K,p;d,r)$ from face, edge, and vertex data \citep{schumaker1979,schumaker1984,alfeldschumaker1987,alfeldschumaker1990,lai_schumaker2007}. The central question is to identify the correction to this lower bound and to determine when it vanishes.

Homological spline theory packages that correction into the Billera--Schenck--Stillman complex and its relatives \citep{billera1988,billera_rose1991,billera_rose1992,rose1995,rose2004,yuzvinsky1992,schenck_stillman1997a,schenck_stillman1997b,schenck1997spectral,schenck_stiller2002}. Relative cellular homology explains why a disk with its boundary removed has a finite-dimensional correction in each degree, while sheaf and finite-element viewpoints connect the same construction to local-to-global compatibility \citep{christiansen2010,christiansen_gillette2016,curry2018}. In the coned formulation, an interior edge $e$ contributes the principal ideal $J(e)=\langle\ell_e^{r+1}\rangle$ in a graded polynomial ring. Relations among these powers are local syzygies. The coefficients that can be absorbed by the other edges at a vertex are colon ideals, so the spline dimension problem becomes a question in graded commutative algebra \citep{eisenbud1995,cox_little_oshea2015,hartshorne1977}. Related spline, finite-element, and recent homological dimension studies provide the broader context \citep{deboor2001,morgan_scott1975,hong1991,dipasquale2012,dipasquale2014,tohaneanu2005,schenckstillmanyuan2020,zhengdengwu2026jump,wudeng2026landscape,wudeng2026universal,wudeng2026cubic,yuan2026sheaf}.

The one-edge case provides the model for the present problem. DiPasquale and Yuan prove that, when $\tau$ is the only totally interior edge, the BSS correction is
\[
H_1(\BSS)\cong
R/\bigl((A_u:J(\tau))+(A_v:J(\tau))\bigr)(-r-1),
\]
and they derive the corresponding Hilbert-function formula and a degree threshold \citep[Theorem~6.1 and Corollary~4.3]{dipasqualeyuan2024}. Two meeting totally interior edges introduce a new common-vertex interaction. The Yuan--Stillman counterexample to the conjectured universal threshold shows why this interaction cannot be replaced by a slope count alone \citep{yuanstillman2019}. Our motivation is therefore to separate the part controlled by endpoint colon ideals from the part carried by common-vertex syzygies.

We study exactly two meeting totally interior edges $e_1=v_0v_1$ and $e_2=v_0v_2$. Put
\[
I_i=A_i:J(e_i),\qquad
\mathcal K_0=\{aE_1+bE_2:\ a\ell_{e_1}^{r+1}+b\ell_{e_2}^{r+1}\in A_0\},
\]
and
\[
M(K,p;r)=\frac{RE_1\oplus RE_2}{I_1E_1+I_2E_2+\mathcal K_0}.
\]
\begin{sloppypar}\raggedright
The direct two-edge elimination lemma below gives $H_1(\BSS)\cong M(K,p;r)(-r-1)$, so the exact criterion is the Schumaker lower bound plus the Hilbert function of $M$ in degree $d-r-1$.
\end{sloppypar}

The contributions are the following.
\begin{enumerate}[label=\textbf{(\arabic*)},leftmargin=*]
\item For a disk with exactly two meeting totally interior edges, we prove an unconditional two-generator presentation of the BSS first homology, valid for all $d$ and $r$.
\item We give a syzygetic separation condition under which the common-vertex relations split into the two coordinate directions. Under this condition the Hilbert-function correction is the sum of two quotient Hilbert functions, which is the precise sense in which the one-edge contributions add.
\item We treat the coupled case by an exact degree-by-degree Macaulay matrix. Its rank gives the Hilbert function of $M(K,p;r)$ and yields the corresponding determinantal description of rank jumps.
\item We provide rational test configurations, exact row reductions, and a smoothing-cofactor benchmark. The computations illustrate the criteria and are finite checks rather than a universal dimension formula.
\end{enumerate}

\section{Homological setup and the two-edge presentation}\label{sec:setup}
We fix the combinatorial and boundary conventions used throughout. The triangulation $K$ is a finite, pure, straight-line triangulation of a polygonal disk. Its boundary subcomplex is $\partial K$, and
\[
K_i^\circ=K_i\setminus (\partial K)_i\qquad (i=0,1)
\]
denotes the relative interior vertices and edges. A legal realization $p$ is an embedding by straight triangles with positively oriented faces, disjoint relative interiors of nonadjacent faces, and no edge incident to more than two faces. We assume that the only totally interior edges are
\[
e_1=v_0v_1,\qquad e_2=v_0v_2,
\]
where $v_0,v_1,v_2\in K_0^\circ$ and $e_1,e_2$ share $v_0$. No assertion below applies to a triangulation with a third totally interior edge or to a non-disk without an additional homological term.

\begin{figure}[!ht]
\centering
\includegraphics[width=.60\linewidth]{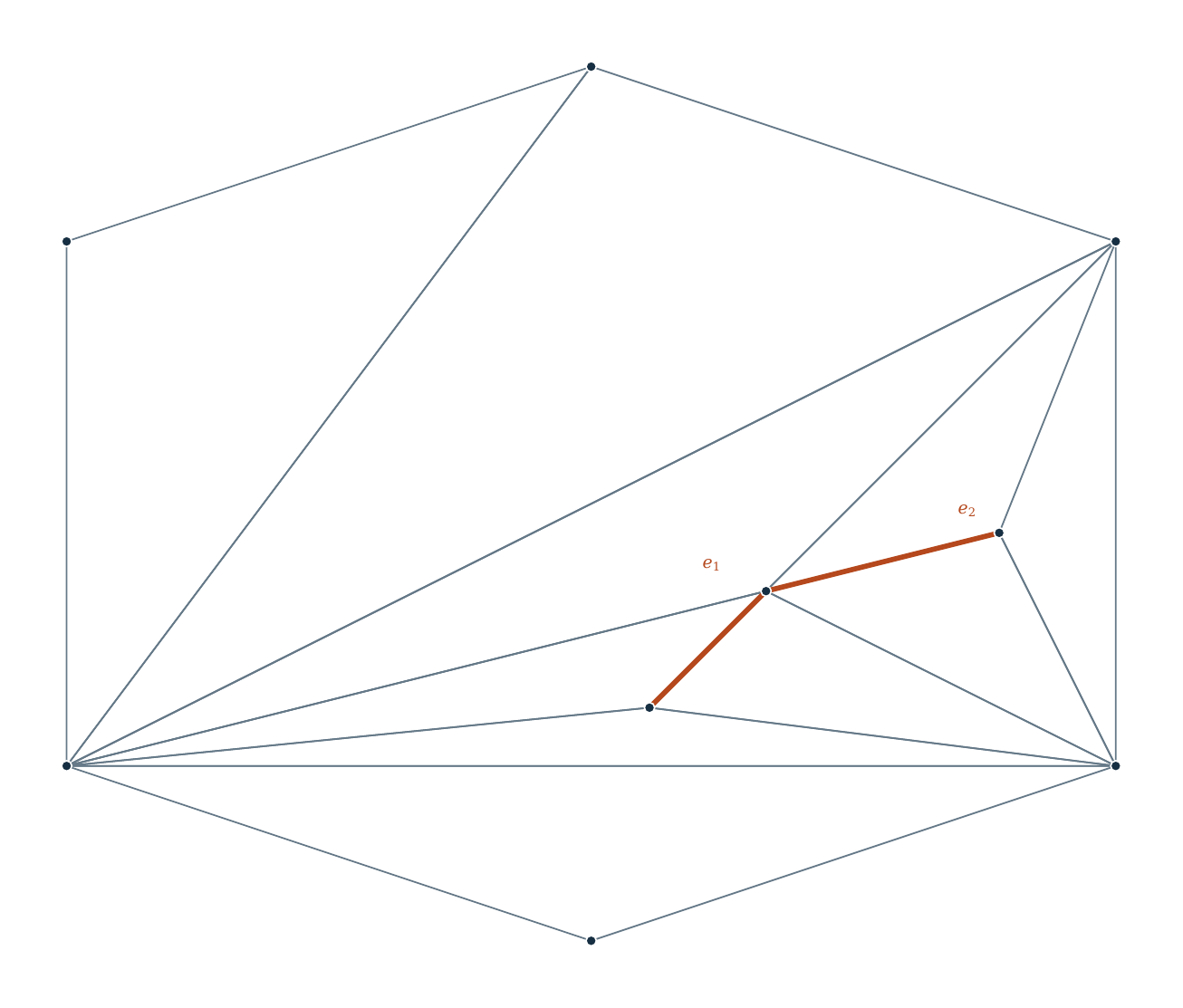}
\caption{Exact rational benchmark triangulation used throughout the paper. The two totally interior primal edges $e_1$ and $e_2$ are highlighted in red.}
\label{fig:mesh}
\end{figure}
The benchmark realization used for the finite checks is shown in Figure~\ref{fig:mesh}.

\begin{figure}[!ht]
\centering
\includegraphics[width=.52\linewidth]{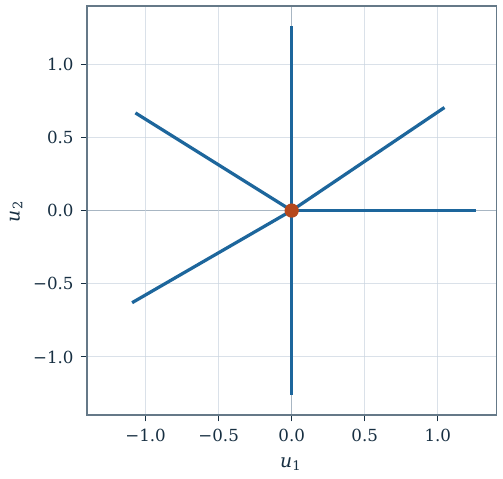}
\caption{Supporting directions at the common vertex. The light coordinate grid records the local $(u_1,u_2)$ slice, while the six blue rays are the supporting directions used in the local relation module.}
\label{fig:directions}
\end{figure}

Let $R=\R[x,y,z]$ with its standard grading and let $\widehat K$ be the cone over $K$. For an interior edge $e$, let $\ell_e\in R_1$ be a homogeneous equation of its coned supporting plane and define
\[
q_e:=\ell_e^{r+1}\in R_{r+1},\qquad J(e):=\langle q_e\rangle.
\]
The degree of $q_e$ is $r+1$. Put
\[
J(v)=\sum_{e\ni v}J(e).
\]
The supporting directions at the common vertex are illustrated schematically in Figure~\ref{fig:directions}. The six rays record local supporting-line direction classes at the common vertex; they are not intended to list every edge of the global triangulation.
The relative chain complex and its ideal subcomplex are
\[
\mathcal R_\bullet:
\bigoplus_{\sigma\in K_2}R\longrightarrow
\bigoplus_{e\in K_1^\circ}R\longrightarrow
\bigoplus_{v\in K_0^\circ}R,
\]
\[
\mathcal J_\bullet:
0\longrightarrow
\bigoplus_{e\in K_1^\circ}J(e)\longrightarrow
\bigoplus_{v\in K_0^\circ}J(v).
\]
Here is the signed incidence convention. Orient every edge $e=[u,v]$ once and write $[w:e]=+1$ if $w=v$, $[w:e]=-1$ if $w=u$, and $[w:e]=0$ otherwise. In the relative pair $(K,\partial K)$,
\[
\partial_1 e=\sum_{w\in K_0^\circ}[w:e]\,w.
\]
Thus an edge with two interior endpoints has $\partial_1e=v-u$, an edge with one interior endpoint has $\partial_1e=\pm w$, and an edge whose two endpoints lie on $\partial K$ has $\partial_1e=0$ in the relative complex. The ideal differential uses exactly the same signs,
\[
\partial_1(q_eE_e)=\sum_{w\in K_0^\circ}[w:e]\,q_e\,w.
\]
Equivalently, introduce a marked copy $E_{w,e}$ of the edge generator in the vertex summand $J(w)$ for every incidence $w\in e$. Then
\[
\partial_1(E_e)=\sum_{w\in K_0^\circ}[w:e]\,E_{w,e},
\qquad q_eE_{w,e}\in J(w).
\]
Local syzygies at $w$ are relations among the marked generators $E_{w,e}$ whose image under $E_{w,e}\mapsto q_e$ is zero.

The face differential is the signed sum of its oriented edges. This lists every edge-generator incidence, including the double-boundary, single-interior, and double-interior endpoint cases. We use the standard grading on every displayed ideal. Equivalently, after choosing the generator $E_e$ of $J(e)$, the edge summand is written as $R(-r-1)E_e$, with $\deg E_e=r+1$ and the map $E_e\mapsto q_e$ of degree zero. This convention fixes all shifts below.
The BSS complex is $\BSS=\mathcal R_\bullet/\mathcal J_\bullet$. By the standard coning isomorphism and the Euler characteristic identity,
\begin{equation}\label{eq:bss-dimension}
\dim S_d^r(K,p)=L(K,p;d,r)+\dim H_1(\BSS)_d.
\end{equation}
Here $L$ is Schumaker's lower bound with the actual supporting-line counts. We write
\[
D(K,p;d,r):=\dim S_d^r(K,p),\qquad E(K,p;d,r):=D(K,p;d,r)-L(K,p;d,r).
\]
Under the disk and relative-boundary assumptions above, the cellular relative chain complex computes $H_*(K,\partial K;R)$. Since $(K,\partial K)$ is homotopy equivalent to $(D^2,S^1)$, cellular homology gives
\[
H_1(\mathcal R_\bullet)=H_1(K,\partial K;R)=0,
\qquad
H_0(\mathcal R_\bullet)=H_0(K,\partial K;R)=0,
\]
by the relative cellular homology theorem \citep{bredon1997,weibel1994}. Consequently, the long exact sequence of
$0\to\mathcal J_\bullet\to\mathcal R_\bullet\to\BSS\to0$ gives
\[
E(K,p;d,r)=\dim H_1(\BSS)_d=\dim H_0(\mathcal J_\bullet)_d.
\]
For the benchmark table we evaluate $L$ by the standard local formula. Put $P_t=\binom{t+2}{2}$ for $t\geq0$ and $P_t=0$ for $t<0$. If $d<r+1$, then $L=P_d$. If $d\geq r+1$, let $n_v$ be the number of distinct supporting lines through an interior vertex and set
\[
\sigma_v(d,r)=\sum_{j=1}^{d-r}\bigl(r+1-j(n_v-1)\bigr)_+,
\qquad
L=P_d+|K_1^\circ|P_{d-r-1}-\sum_{v\in K_0^\circ}\bigl(P_d-P_r-\sigma_v(d,r)\bigr).
\]
The exact benchmark computes $n_v$ from the rational coordinates, so the displayed $L$ values are independently checked before forming $D-L$.

\begin{figure}[!ht]
\centering
\includegraphics[width=.78\linewidth]{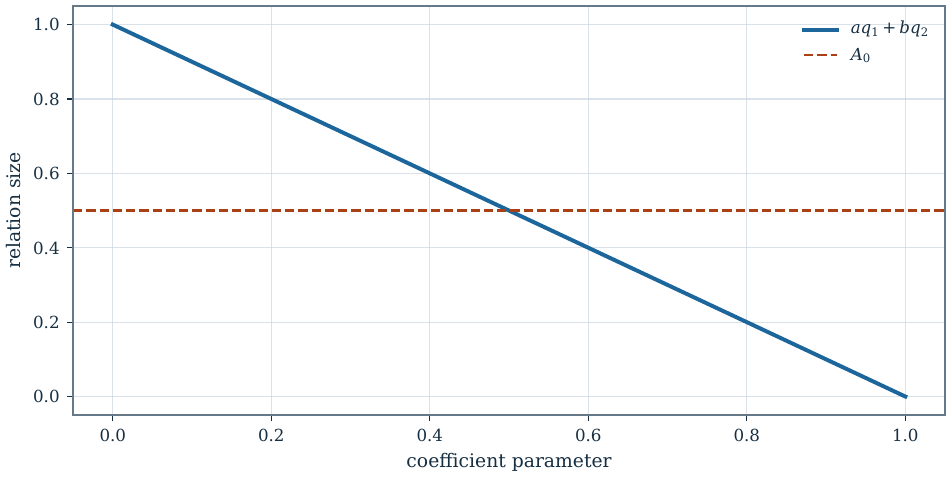}
\caption{Schematic local syzygy coefficient curves at a vertex.}
\label{fig:syzygy}
\end{figure}

Let $\widetilde F=R(-r-1)\widetilde E_1\oplus R(-r-1)\widetilde E_2$. The local syzygy module at a vertex $v$ is
\[
\operatorname{Syz}_v(q):=\ker\!\left(\bigoplus_{e\ni v}R(-r-1)\widetilde E_e\xrightarrow{\ (a_e)\mapsto\sum a_eq_e\ }R\right).
\]
Figure~\ref{fig:syzygy} gives a schematic view of local coefficient relations.
Thus a homogeneous relation of coefficient degree $t$ has total degree $t+r+1$ in $\widetilde F$. The presentation of $H_0(\mathcal J_\bullet)$ by edge generators and these vertex syzygies gives a canonical quotient
\[
H_0(\mathcal J_\bullet)\cong \widetilde F/\widetilde{\mathcal K},
\]
where $\widetilde{\mathcal K}$ is generated by all local relations
\[
\sum_{e\ni v}a_e\widetilde E_e,
\qquad
\sum_{e\ni v}a_e\ell_e^{r+1}=0.
\]
The same long exact sequence gives
\begin{equation}\label{eq:h0h1}
H_1(\BSS)\cong H_0(\mathcal J_\bullet).
\end{equation}
For the rest of the paper we remove the common edge shift by putting
$F=RE_1\oplus RE_2$ with $\deg E_i=0$.  The coefficient relations define
$M=F/\mathcal K$.

For $i=1,2$, let $A_i$ be the ideal generated by the powers $q_e$ over all
interior edges $e$ incident with $v_i$ other than $e_i$.  At the common vertex
let $A_0$ be the corresponding ideal after omitting both total edges.  Put
\[
I_i=A_i:J(e_i),
\qquad
\mathcal K_0=\{aE_1+bE_2:
aq_{e_1}+bq_{e_2}\in A_0\}.
\]

The endpoint reduction can be made directly in the cokernel, so no
normal-form or mapping-cone hypothesis is needed in this two-edge setting.
Let $B_v$ be the ideal generated by $q_e$ over all interior edges $e$ incident
to $v$ whose other endpoint is on $\partial K$.  If $w$ is an interior vertex
not incident with $e_1$ or $e_2$, then $J(w)=B_w$ and its summand dies in
$H_0(\mathcal J_\bullet)$.  At the three endpoints put
\[
W_0=J(v_0)/B_{v_0},\qquad W_i=J(v_i)/B_{v_i}\quad(i=1,2).
\]
Then $W_0$ is generated by the two classes of $q_{e_1},q_{e_2}$, while
$W_i$ is generated by the class of $q_{e_i}$.  The two total edges give the
only remaining incidence relations, hence
\[
H_0(\mathcal J_\bullet)\cong
\frac{W_0\oplus W_1\oplus W_2}
 {\langle(q_{e_1},-q_{e_1},0),(q_{e_2},0,-q_{e_2})\rangle}.
\]
This is the direct three-vertex quotient of the vertex ideals modulo the
boundary-endpoint ideals.

\begin{lemma}[Direct two-edge elimination]\label{lem:direct-two-edge}
Suppose that $e_1=v_0v_1$ and $e_2=v_0v_2$ are the only totally interior
edges of the disk triangulation.  Set
\[
A_i=B_{v_i},\qquad A_0=B_{v_0},\qquad
I_i=A_i:J(e_i),
\]
and
\[
\mathcal K_0=\{aE_1+bE_2:
 aq_{e_1}+bq_{e_2}\in A_0\}.
\]
Then the map sending $E_i$ to the class of $q_{e_i}$ in the $v_0$ summand
induces an unconditional graded isomorphism
\[
H_0(\mathcal J_\bullet)\cong
\frac{RE_1\oplus RE_2}{I_1E_1+I_2E_2+\mathcal K_0}.
\]
\end{lemma}
\begin{proof}
Quotient the $v$-summand $J(v)$ by $B_v$.  Every edge with one interior
endpoint maps onto one of the summands being quotiented, and every interior
vertex not incident with a totally interior edge is therefore zero.  The
remaining modules are generated by $q_{e_1},q_{e_2}$ at $v_0$ and by
$q_{e_i}$ at $v_i$.  The two edge images identify the $v_i$ generator with
the corresponding $v_0$ generator.  Moving a coefficient from $v_i$ to
$v_0$ is therefore always possible.  The coefficient is killed at $v_i$
exactly when $a q_{e_i}\in A_i$, which gives $I_iE_i$.  A relation supported
at $v_0$ is killed exactly when $a q_{e_1}+bq_{e_2}\in A_0$, which gives
$\mathcal K_0$.  These two kinds of relations are exhaustive, proving the
isomorphism by the first isomorphism theorem.
\end{proof}

\begin{proposition}[Unconditional two-edge presentation]\label{prop:two-edge-presentation}
Under the hypotheses of Lemma~\ref{lem:direct-two-edge}, with
$M(K,p;r)$ denoting the unshifted quotient on its right-hand side,
\[
H_1(\BSS)\cong M(K,p;r)(-r-1),
\qquad
M(K,p;r)=\frac{R E_1\oplus R E_2}{I_1E_1+I_2E_2+\mathcal K_0}.
\]
\begin{equation}\label{eq:exact-criterion}
\dim S_d^r(K,p)=L(K,p;d,r)+\dim M(K,p;r)_{d-r-1}.
\end{equation}
The correction is zero when $d-r-1<0$.
\end{proposition}
\begin{proof}
The disk relative complex has $H_1(\mathcal R_\bullet)=H_0(\mathcal R_\bullet)=0$,
so the long exact sequence gives $H_1(\BSS)\cong H_0(\mathcal J_\bullet)$.
Apply Lemma~\ref{lem:direct-two-edge} and restore the edge-generator shift
$r+1$.
\end{proof}

\section{Decoupling, coupling, and closed formulas}\label{sec:main}
We now state a sufficient condition under which the two generators separate. Let $\pi_i:RE_1\oplus RE_2\to RE_i$ be the coordinate projections.

\begin{definition}[Syzygetic separation]
The two totally interior edges are syzygetically separated at degree $r$ if
\[
\mathcal K_0=\pi_1(\mathcal K_0)E_1\oplus \pi_2(\mathcal K_0)E_2.
\]
Equivalently, every projected common-vertex relation can be replaced by relations supported on a single total edge.
\end{definition}

\begin{theorem}[Separated Hilbert-function formula]\label{thm:separated}
Assume syzygetic separation. Then
\[
M(K,p;r)\cong R/B_1\oplus R/B_2,
\]
where
\[
B_i=I_i+\pi_i(\mathcal K_0).
\]
Thus
\begin{equation}\label{eq:separated-formula}
\dim S_d^r(K,p)=L(K,p;d,r)
+\HF(R/B_1,d-r-1)+\HF(R/B_2,d-r-1).
\end{equation}
If $B_1=B_2=R$, then the Schumaker lower bound is exact in every degree.
\end{theorem}

\begin{figure}[!ht]
\centering
\includegraphics[width=.78\linewidth]{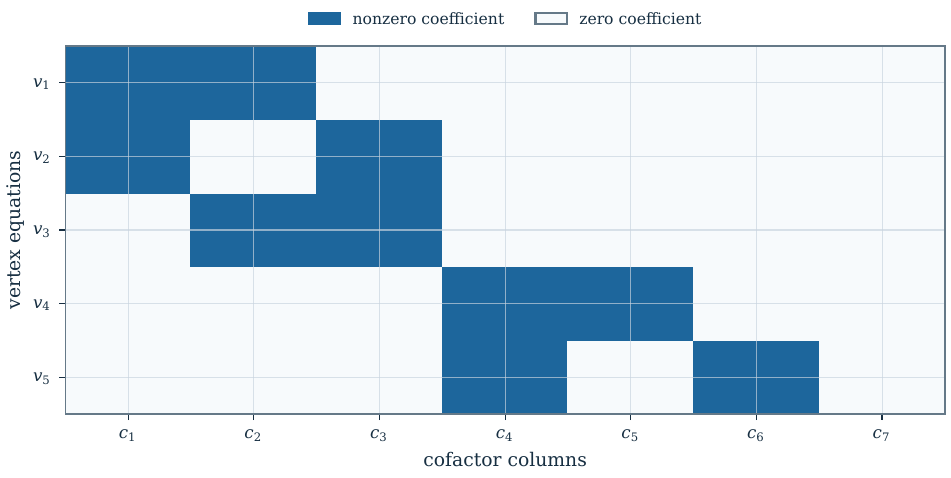}
\caption{Schematic relation matrix in the separated case. Rows are vertex equations and columns are cofactor columns. Dark-blue cells indicate nonzero support and pale cells indicate zero support. Coefficient values and monomial multiplicities are suppressed.}
\label{fig:separated-matrix}
\end{figure}

\begin{proof}
Under separation, the denominator of the module $M$ is the direct sum $B_1E_1\oplus B_2E_2$. The quotient splits. Taking the degree $d-r-1$ Hilbert function gives \eqref{eq:separated-formula}.\end{proof}
The block structure of the separated relation matrix is shown schematically in Figure~\ref{fig:separated-matrix}.

\begin{figure}[!ht]
\centering
\includegraphics[width=.78\linewidth]{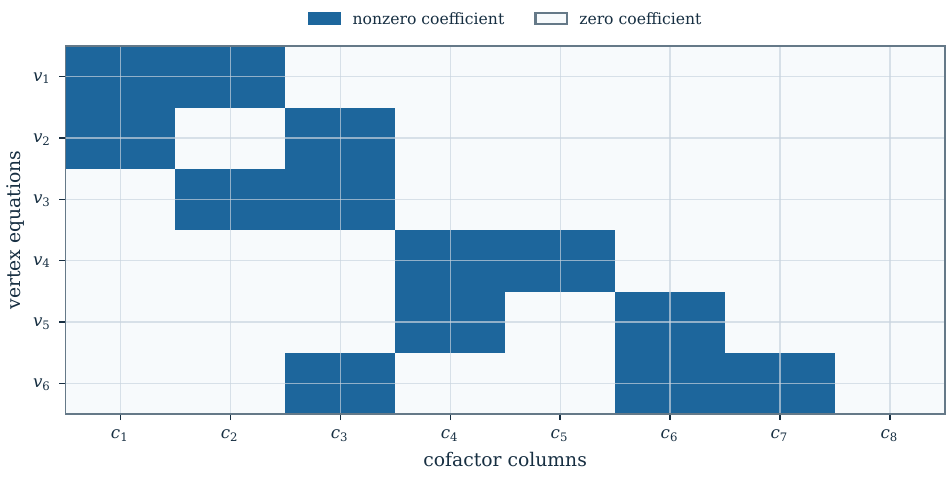}
\caption{Schematic relation matrix with a coupled common-vertex row. Dark-blue cells indicate nonzero support and pale cells indicate zero support. The extra row records the common-vertex coupling, while coefficient values are suppressed.}
\label{fig:coupled-matrix}
\end{figure}

The general coupled case can be represented by a finite syzygy matrix. Choose homogeneous generators $u_1,\dots,u_m$ of $\mathcal K_0$ and write
\[
u_j=a_jE_1+b_jE_2.
\]
Then $M$ is the cokernel of the graded map
\[
\Phi:R^m\longrightarrow RE_1\oplus RE_2,
\qquad
u_j\longmapsto (a_j,b_j).
\]
The exact correction is the Hilbert function of $\operatorname{coker}\Phi$ after quotienting by the endpoint colon ideals. This yields a practical test.
The coupled row pattern is illustrated schematically in Figure~\ref{fig:coupled-matrix}.

For clarity, all matrices in this paper use fixed monomial bases. For $t\geq0$, set
\[
\mathcal M_t=\{x^ay^bz^c:a+b+c=t\},
\]
ordered lexicographically. If $g\in R_t$, let $[g]_{\mathcal M_t}$ be its coefficient column in this basis. For a fixed realization $p$, the degree-$q$ relation matrix $T_q(p)$ is obtained by concatenating the columns
\[
[m f]_{\mathcal M_q}\,\oplus\,0,\qquad
0\,\oplus\,[m g]_{\mathcal M_q},\qquad
([m a_j]_{\mathcal M_q},[m b_j]_{\mathcal M_q})
\]
for all monomial multipliers $m$ of the required degree and for generators $f$ of $I_1$, $g$ of $I_2$, and $u_j=a_jE_1+b_jE_2$ of $\mathcal K_0$. The target is the fixed vector space $R_qE_1\oplus R_qE_2$, of dimension $2\binom{q+2}{2}$. Thus the local image is not treated as an abstract $p$-dependent vector space. Its dimension is the rank of this explicit coefficient matrix.

\Needspace{18\baselineskip}
\begin{theorem}[Determinantal test for the coupled case]\label{thm:determinantal}
Fix homogeneous Groebner bases for $I_1$, $I_2$, and the coefficient ideals occurring in the rows of $\Phi$. For every $q\geq0$, the value of
\[
\dim M_q
\]
is determined by the rank of the degree-$q$ Macaulay matrix of the relations $I_1E_1+I_2E_2+\mathcal K_0$. In particular, if $q=d-r-1\geq0$ and $T_q$ maps the degree-$q$ relation generators to $R_qE_1\oplus R_qE_2$, then
\[
\dim S_d^r(K,p)=L(K,p;d,r)+2\binom{q+2}{2}-\rank(T_q).
\]
For $q<0$ the correction is zero. Here $T_q$ is the exact coefficient matrix of all degree-$q$ relations, including the appropriate monomial multiples of the generators of $I_1$, $I_2$, and $\mathcal K_0$. For a fixed polynomial parameterization and on a localized open set where all chosen denominators have been cleared, the entries of $T_q$ are polynomial functions of the parameters. The chosen colon-ideal and Groebner-basis generators can change across parameter strata, so this polynomial description is made separately on each such stratum.\end{theorem}

\begin{proof}
The degree-$q$ piece of the quotient defining $M$ is the quotient of a finite-dimensional vector space by the degree-$q$ relation space. A Macaulay matrix computes that relation space exactly. The final statement follows because each $\ell_e$ has polynomial coordinate entries and no slope denominator is introduced.\end{proof}

\begin{remark}[Scope of the rank statement]
For a fixed rational realization, the ranks of $T_q(p)$ and of the smoothing-cofactor matrix are exact ranks over $\mathbb Q$. A finite scan in $(d,r)$ does not prove a statement for all degrees or all realizations. A symbolic certificate for a parameterized realization would require an ideal computation with the relevant minors and the nondegeneracy inequalities. We do not claim such a certificate for the numerical scans in Section~\ref{sec:examples}.
\end{remark}

\begin{figure}[!ht]
\centering
\includegraphics[width=.78\linewidth]{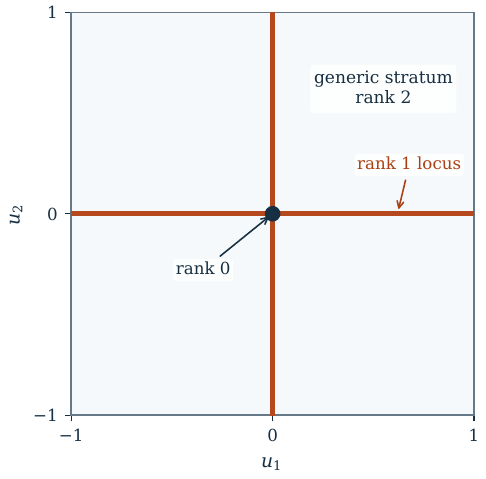}
\caption{Schematic determinantal rank stratification in a two-parameter slice. The red cross is the rank-$1$ locus, the generic stratum has rank $2$, and the origin is the rank-$0$ intersection. The labels identify the three strata without claiming a full parameter-space certificate.}
\label{fig:determinantal}
\end{figure}

\begin{corollary}[Generic and exceptional coordinates]\label{cor:generic}
Assume that the colon and Groebner data are fixed on a constructible parameter stratum. Then, for fixed $d,r$, the correction $\dim M_{d-r-1}$ is constant on a nonempty Zariski-open subset of that stratum. If $T_q$ has $N$ rows, the locus $\rank T_q=s$ is described by the vanishing of all $(s+1)\times(s+1)$ minors together with the nonvanishing of at least one $s\times s$ minor, equivalently $V(I_{s+1})\setminus V(I_s)$ for the determinantal ideals $I_j$ generated by all $j\times j$ minors. Algebraically, one may first localize to a parameter stratum and saturate only by explicitly named polynomial degeneracy factors, such as face-area and selected line-coincidence factors. The resulting algebraic locus must then be intersected with the strict real inequalities expressing the noncrossing and orientation conditions.
\end{corollary}
The determinantal rank-jump picture is illustrated schematically in Figure~\ref{fig:determinantal}; it is not a symbolic certificate for the full parameter space.

\begin{remark}
The corollary concerns the correction module. A change in the number of supporting lines changes $L$ itself. Thus a dimension jump can be local, global, or a sum of both effects.
\end{remark}

\section{Examples and exact computations}\label{sec:examples}
\subsection{A rational two-edge model}
We use the common-endpoint model with total edges $e_1=v_0v_1$ and $e_2=v_0v_2$. The global rational realization used by the benchmark is the following fixed configuration
\[
v_0=(1,0),\quad v_1=(1/3,-2/3),\quad v_2=(7/3,1/3),
\]
with boundary vertices $b_0=(-3,-1),b_1=(0,-2),b_2=(3,-1),b_3=(3,2),b_4=(0,3),b_5=(-3,2)$ and the face list fixed by the triangulation. The line forms are computed as homogeneous cross products, so all matrices have rational entries. The figures use these same coordinates, with no silent affine change.

For $r=2$, a second legal realization of the same face table gives a genuine coupled degree-zero relation. With $v_1=(0,-1/2)$ and $v_2=(5/2,1/2)$, the common-vertex forms in the basis $s=x-z$, $t=y$ are $f_1=s-4t$, $f_2=s+2t$, $f_3=-2s+2t$, while $\ell_{e_1}=s/2-t$ and $\ell_{e_2}=-s/2+3t/2$. The exact identity $720\ell_{e_1}^3+576\ell_{e_2}^3+20f_1^3+2f_2^3+5f_3^3=0$ gives $5E_1+4E_2\in\mathcal K_0$. The endpoint degree-zero colon tests vanish, so $\dim M_0=1$, and the independent smoothing-cofactor ranks give $D=13$, $L=12$ at $d=3$ and $D=26$, $L=26$ at $d=4$. An exact rational validity check for this realization confirms positive orientation of all ten faces, no crossing of disjoint edges, a single six-edge boundary cycle, Euler characteristic one, and exactly the two totally interior edges.

\begin{enumerate}[label=(\alph*)]
\item If the common-vertex syzygies reduce to coordinate relations, the separation theorem applies and $M$ splits as two principal quotients.
\item If a common syzygy has both coordinates nonzero, the coupled Macaulay matrix records its contribution degree by degree. No first nonzero degree is asserted without a separate colon-ideal certificate.
\item The endpoint vanishing mechanism is described symbolically in the one-edge comparison. The reported benchmark does not certify a general slope-count implication.
\end{enumerate}

\begin{figure}[!ht]
\centering
\includegraphics[width=.78\linewidth]{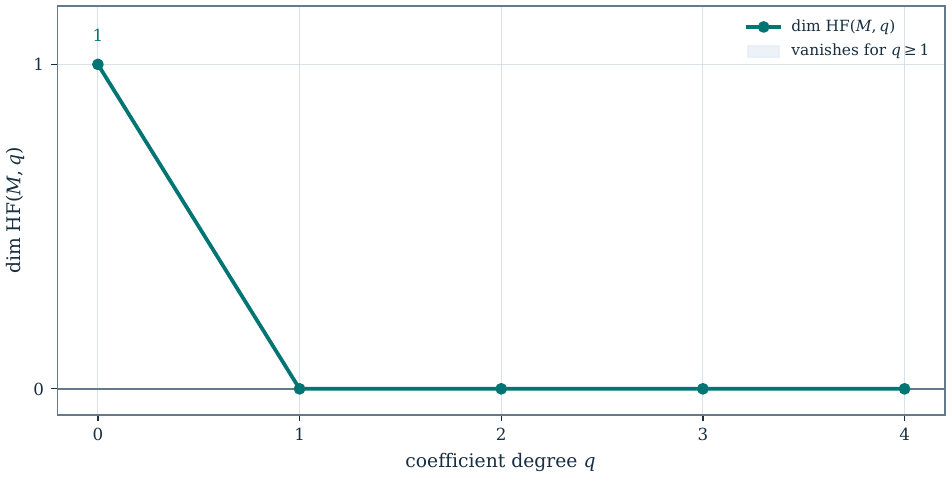}
\caption{Exact $r=2$ separated certificate. The line records $\dim\HF(M,q)$ for $q=0,\ldots,4$: it equals $1$ at $q=0$ and vanishes for every $q\geq1$.}
\label{fig:separated-hilbert}
\end{figure}

\begin{figure}[!ht]
\centering
\includegraphics[width=.78\linewidth]{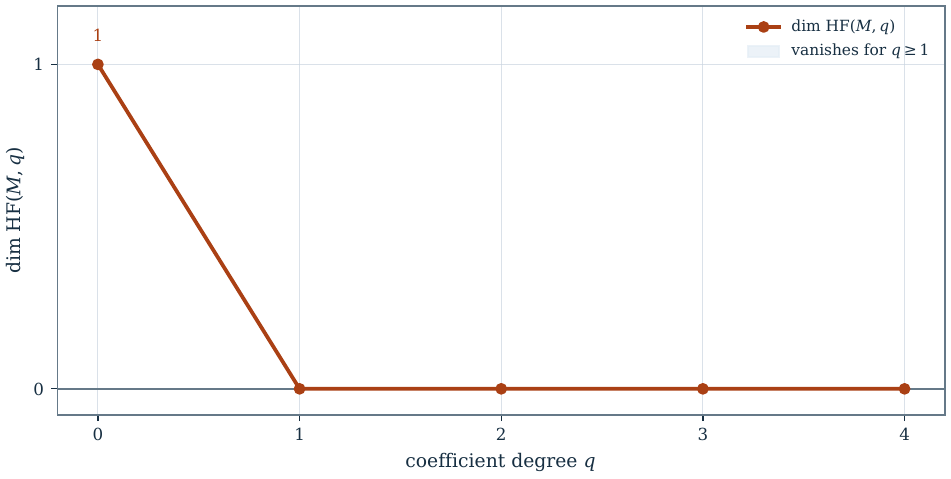}
\caption{Exact $r=2$ coupled certificate. The line records $\dim\HF(M,q)$ for $q=0,\ldots,4$: it equals $1$ at $q=0$ and vanishes for every $q\geq1$. The coupling is encoded in the relation module described in the text.}
\label{fig:coupled-hilbert}
\end{figure}

The symbolic cases are the two-edge analogue of the local vanishing mechanism used by DiPasquale and Yuan in the one-edge case. The independent rational benchmark checks spline nullities for one legal realization. It does not establish a universal slope-count criterion or a separated/coupled colon-ideal classification.
Figures~\ref{fig:separated-hilbert} and~\ref{fig:coupled-hilbert} show the exact $r=2$, $q=0$ Hilbert value for the two rational certificates described below. The degree table in Table~\ref{tab:rational-dimensions} is separate and records the exact $r=0,1$ benchmark.

\begin{table}[t]
\centering
\caption{Exact benchmark values over $\mathbb Q$ for the rational two-edge triangulation. The $\HF(M,q)$ and $\rank(T_q)$ columns follow from the unconditional two-edge presentation and the independently computed identity $D-L=\HF(M,q)$.}
\label{tab:rational-dimensions}
\small
\begin{tabular}{c|c|r|r|r|r|r}
\toprule
$r$ & $d$ & $L$ & $D-L$ & $q$ & $\HF(M,q)$ & $\rank(T_q)$\\
\midrule
0&0&1&0&-1&0&0\\
0&1&9&0&0&0&2\\
0&2&27&0&1&0&6\\
0&3&55&0&2&0&12\\
0&4&93&0&3&0&20\\
0&5&141&0&4&0&30\\
0&6&199&0&5&0&42\\
1&0&1&0&-2&0&0\\
1&1&3&0&-1&0&0\\
1&2&9&0&0&0&2\\
1&3&25&0&1&0&6\\
1&4&51&0&2&0&12\\
1&5&87&0&3&0&20\\
1&6&133&0&4&0&30\\
\bottomrule
\end{tabular}
\end{table}

The rows with $r=0$ use continuous piecewise polynomials and the rows with $r=1$ use $C^1$ smoothness. The benchmark verifies $D=L+(D-L)$ entry by entry. It records 12 interior edges and the two totally interior edges $v_0v_1$ and $v_0v_2$. These values are exact over $\mathbb Q$ and are a verification of one rational realization, not a dimension formula for all two-edge triangulations. The same construction can be evaluated on any prescribed finite degree range.
\subsection{A local rational separated certificate}
\paragraph{The $r=0$ sanity check.}
An exact local separated certificate is generated from the same global rational triangulation by exact elimination. At $r=0$ it records
\[
q_{e_1}=\frac23x-\frac23y-\frac23z,\qquad
q_{e_2}=-\frac13x+\frac43y+\frac13z,
\]
and the two endpoint ideals together with the three non-total forms at the common vertex. Their Groebner basis is $\langle x-z,y\rangle$, and both total forms lie in $A_0$. The endpoint colon calculations give
\[
I_1=I_2=\langle1\rangle,\qquad \mathcal K_0=RE_1\oplus RE_2,\qquad M_{\mathrm{local}}=0.
\]
The certificate records the exact Groebner bases and the full-rank values $\rank(T_q)=2,6,12,20,30$ for $q=0,1,2,3,4$, with $\HF(M_{\mathrm{local}},q)=0$.

This is a real separated local configuration extracted from the same global coordinates and faces used by the benchmark.

For this mesh, the direct two-edge elimination lemma identifies the displayed local quotient with global $H_0(\mathcal J_\bullet)$ and hence with the BSS correction; no extra elimination hypothesis is required.
For this concrete rational stratum, the displayed $1/3$ coefficients are cleared by multiplying the line forms by $3$. The denominator factor $3$ and every face-area numerator are nonzero constants, so the localized open set has no further parameter subdivision. In a genuine parameter family, the colon and Groebner generators would have to be recomputed on each stratum after the corresponding denominator factors are inverted.
\subsection{Comparison with the one-edge formula}
For one totally interior edge $\tau$, DiPasquale and Yuan prove
\[
H_1(\BSS)\cong
R/(J_1:J(\tau)+J_2:J(\tau))(-r-1).
\]
The two-edge formula in Proposition \ref{prop:two-edge-presentation} has two endpoint colon ideals for each generator and the additional coupled module $\mathcal K_0$. Setting $\mathcal K_0=0$ gives an additive formula only when the two total edges do not interact. This is why the one-edge theorem cannot be applied by summing two copies when the edges meet.

\subsection{A Morgan--Scott-type obstruction}
The classical Morgan--Scott split has three totally interior edges and a triangular interaction cycle. It is therefore outside the present two-edge theorem. Nevertheless, its BSS presentation provides a useful stress test. Deleting one total edge breaks the cycle, while retaining two meeting edges leaves a two-generator module whose common-vertex relation is the local remnant of the cycle.

\subsection{A degree threshold experiment}
\begin{figure}[!ht]
\centering
\includegraphics[width=.78\linewidth]{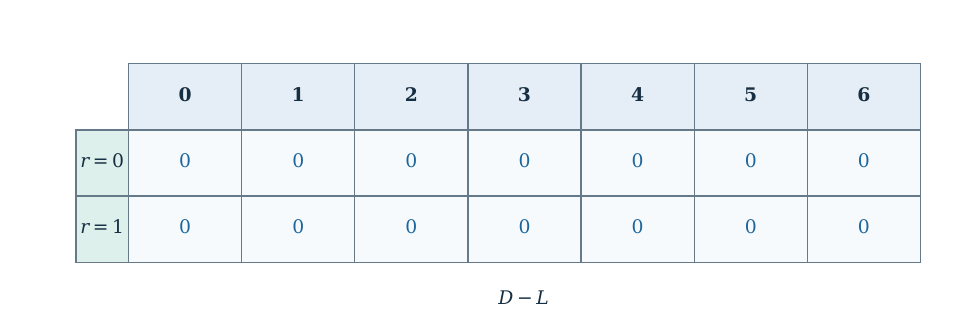}
\caption{Exact benchmark corrections from Table~\ref{tab:rational-dimensions}. The two rows list $D-L$ for $r=0$ and $r=1$ at $d=0,\ldots,6$; every displayed entry is zero.}
\label{fig:stabilization}
\end{figure}

For each rational test mesh, we compute $\HF(M,q)$ for a requested finite range, with the default scan $0\leq q\leq12$. The last nonzero degree in that scan is an exact statement only for the tested range. The calculation is performed over $\mathbb Q$, with a separate floating-point run used only for visualization. No numerical rank is used in the stated examples, and no finite scan is presented as a proof of eventual stabilization in general.
The finite-scan profiles are shown schematically in Figure~\ref{fig:stabilization}.

\section{Algorithms and reproducibility}\label{sec:computations}
The computational pipeline has five steps. All reported benchmark ranks were computed exactly over $\mathbb Q$ with fixed monomial bases on a standard desktop computer using Python and SymPy.
\begin{enumerate}
\item Encode the face list and the legal orientation chamber.
\item Form every homogeneous line equation from the two endpoint coordinates.
\item Form the BSS local ideals, with $q_e=\ell_e^{r+1}$ of degree $r+1$. The endpoint colon ideals are the symbolic objects defined in Section~\ref{sec:setup}; the reported global benchmark does not claim to compute them.
\item Fix the ordered monomial basis $\mathcal M_q$ and assemble the degree-$q$ Macaulay and smoothing-cofactor matrices by coefficient extraction. All coordinate dependence appears in matrix entries, not in a changing target basis.
\item Compute exact ranks over $\mathbb Q$, record the matrix dimensions and nullities, and compare the resulting Hilbert function with the Schumaker lower bound.
\end{enumerate}

The calculation checks triangle orientation, boundary connectedness, Euler characteristic, and nonadjacent-edge nonintersection before forming the matrices. The supplied tables are finite certificates for the listed degrees. A complete symbolic certificate for a parameter family would require computing and saturating the relevant minors, which is not attempted here.

\begin{proposition}[Coordinate invariance of the implementation]\label{prop:coordinate}
Replacing any line form $\ell_e$ by a nonzero scalar multiple rescales the corresponding cofactor variables and leaves the rank and Hilbert function unchanged. Applying an affine transformation to all vertices induces a graded automorphism of the homogenized polynomial ring and leaves $\dim S_d^r(K,p)$ unchanged.
\end{proposition}

\begin{proof}
The first assertion follows because multiplication of a column block by a nonzero scalar does not change rank. The second follows from the induced linear change of variables in $R$ and the divisibility criterion for smoothness.\end{proof}

\section{Conclusions and open problems}\label{sec:conclusions}
For exactly two meeting totally interior edges, the direct elimination lemma identifies the BSS correction with the graded module $M(K,p;r)$ built from the two endpoint colon ideals and the common-vertex syzygy module. This yields the exact dimension criterion, the separated Hilbert-function formula, and the degree-by-degree Macaulay rank test for the coupled case. The rational computations verify the stated smoothing-cofactor benchmark and record the Hilbert-function quantities alongside independent matrix ranks.

The theorem is stated for disk triangulations with exactly two meeting totally interior edges. Coupled common-vertex relations can be nonzero, as the explicit certificate $5E_1+4E_2\in\mathcal K_0$ demonstrates, while the theorem still gives their exact degree-by-degree contribution through the Hilbert function of $M(K,p;r)$. No universal closed formula is asserted for triangulations outside the stated incidence pattern. The remaining problems are to control the regularity of $M(K,p;r)$ from local slope data and to construct symbolic parameter-stratum certificates for the determinantal loci. These questions require additional algebraic and geometric hypotheses beyond the finite rational checks reported in this paper.

\appendix
\section{Combinatorial data for the rational benchmark}
For reproducibility, we record the complete combinatorial input used for the rational benchmark. The vertex order is
\[
b_0,b_1,b_2,b_3,b_4,b_5,v_0,v_1,v_2,
\]
with coordinates
\[
\begin{array}{c|ccccccccc}
\text{vertex}&b_0&b_1&b_2&b_3&b_4&b_5&v_0&v_1&v_2\\ \hline
\text{coordinate}&(-3,-1)&(0,-2)&(3,-1)&(3,2)&(0,3)&(-3,2)&(1,0)&(1/3,-2/3)&(7/3,1/3)
\end{array}
\]
The positively oriented faces, written in cyclic order, are
\[
\begin{array}{c|c@{\qquad}c|c}
F_0&[b_0,b_1,b_2]&F_1&[v_0,b_0,v_1]\\
F_2&[b_0,b_2,v_1]&F_3&[b_2,v_0,v_1]\\
F_4&[v_0,b_2,v_2]&F_5&[b_2,b_3,v_2]\\
F_6&[b_3,v_0,v_2]&F_7&[v_0,b_3,b_0]\\
F_8&[b_0,b_3,b_4]&F_9&[b_0,b_4,b_5]
\end{array}
\]
Each unique edge is oriented from the earlier to the later vertex in the order above. In the next table, the signs are the coefficients with which the oriented edge occurs in the boundary of the indicated positively oriented face.
\[
\begin{array}{c|c@{\qquad}c|c}
b_0\to b_1&F_0:+&b_1\to b_2&F_0:+\\
b_0\to b_2&F_0:-,F_2:+&b_0\to v_0&F_1:-,F_7:+\\
b_0\to v_1&F_1:+,F_2:-&v_0\to v_1&F_1:-,F_3:+\\
b_2\to v_1&F_2:+,F_3:-&b_2\to v_0&F_3:+,F_4:-\\
b_2\to v_2&F_4:+,F_5:-&v_0\to v_2&F_4:-,F_6:+\\
b_2\to b_3&F_5:+&b_3\to v_2&F_5:+,F_6:-\\
b_3\to v_0&F_6:+,F_7:-&b_0\to b_3&F_7:-,F_8:+\\
b_3\to b_4&F_8:+&b_0\to b_4&F_8:-,F_9:+\\
b_4\to b_5&F_9:+&b_0\to b_5&F_9:-
\end{array}
\]
This list gives nine vertices, eighteen edges, ten faces, six boundary edges, twelve interior edges, and the two totally interior edges $v_0v_1$ and $v_0v_2$. The exact checks used in Section~\ref{sec:computations} verify the positive face orientations, boundary cycle, nonintersection, and Euler characteristic for this data.

\FloatBarrier
\bibliographystyle{unsrtnat}
\bibliography{references}

@article{yuanstillman2019,
  url = {https://doi.org/10.1016/j.aam.2019.04.004},
  author = {Yuan, Beihui and Stillman, Michael E.},
  title = {A counter-example to the Schenck--Stiller ``2r+1'' conjecture},
  journal = {Advances in Applied Mathematics},
  volume = {110},
  pages = {33--41},
  year = {2019},
  doi = {10.1016/j.aam.2019.04.004}
}

@article{schenckstillmanyuan2020,
  author = {Schenck, Hal and Stillman, Mike and Yuan, Beihui},
  title = {A new bound for smooth spline spaces},
  journal = {Journal of Combinatorial Algebra},
  volume = {4},
  number = {4},
  pages = {359--367},
  year = {2020},
  doi = {10.4171/JCA/43},
  eprint = {1909.13399},
  archivePrefix = {arXiv}
}

@article{tohaneanu2005,
  author = {Tohaneanu, Stefan Ovidiu},
  title = {Smooth planar r-splines of degree 2r},
  journal = {Journal of Approximation Theory},
  volume = {132},
  number = {1},
  pages = {72--76},
  year = {2005},
  doi = {10.1016/j.jat.2004.10.011},
  eprint = {math/0608449},
  archivePrefix = {arXiv}
}

@article{dipasqualeyuan2024,
  url = {https://doi.org/10.1137/23M158317X},
  author = {DiPasquale, Mike and Yuan, Beihui},
  title = {Bivariate splines on a triangulation with a single totally interior edge},
  journal = {SIAM Journal on Applied Algebra and Geometry},
  volume = {8},
  number = {3},
  pages = {686--712},
  year = {2024},
  doi = {10.1137/23M158317X}
}

@misc{zhengdengwu2026jump,
  url = {https://arxiv.org/abs/2611.12996},
  author = {Zheng, Yi and Deng, Jiansong and Wu, Xinyu},
  title = {Geometry-Dependent Dimension Jumps in Planar {$C^r$} Splines at Degree 2r+1},
  year = {2026},
  eprint = {2611.12996},
  archivePrefix = {arXiv}
}

@misc{wudeng2026landscape,
  url = {https://arxiv.org/abs/2610.27814},
  author = {Wu, Xinyu and Deng, Jiansong},
  title = {The Dimension Landscape of Bivariate {$C^2$} Splines},
  year = {2026},
  eprint = {2610.27814},
  archivePrefix = {arXiv}
}

@misc{wudeng2026universal,
  url = {https://arxiv.org/abs/2611.08178},
  author = {Wu, Xinyu and Deng, Jiansong},
  title = {Universal Dimension Formula for Planar {$C^r$} Splines at Degree 3r+1},
  year = {2026},
  eprint = {2611.08178},
  archivePrefix = {arXiv}
}

@article{alfeldschumaker1987,
  author={Alfeld, Peter and Schumaker, Larry L.},
  title={The dimension of bivariate spline spaces of smoothness r for degree d >= 4r+1},
  journal={Constructive Approximation}, volume={3}, number={1}, pages={189--197}, year={1987}, doi={10.1007/BF01890556}
}

@article{alfeldschumaker1990,
  author={Alfeld, Peter and Schumaker, Larry L.},
  title={On the dimension of bivariate spline spaces of smoothness r and degree d=3r+1},
  journal={Numerische Mathematik}, volume={57}, number={1}, pages={651--661}, year={1990}, doi={10.1007/BF01386432}
}

@article{billera1988,
  author={Billera, Louis J.},
  title={Homology of smooth splines: generic triangulations and a conjecture of Strang},
  journal={Transactions of the American Mathematical Society}, volume={310}, number={1}, pages={325--340}, year={1988}, doi={10.2307/2001149}
}

@article{billera_rose1991,
  author={Billera, Louis J. and Rose, Lauren L.},
  title={A dimension series for multivariate splines},
  journal={Discrete and Computational Geometry}, volume={6}, pages={107--128}, year={1991}, doi={10.1007/BF02574695}
}

@article{billera_rose1992,
  author={Billera, Louis J. and Rose, Lauren L.},
  title={Modules of piecewise polynomial functions},
  journal={Mathematische Zeitschrift}, volume={209}, pages={485--497}, year={1992}, doi={10.1007/BF02570892}
}

@incollection{schumaker1979,
  author={Schumaker, Larry L.},
  title={On the dimension of spaces of piecewise polynomials in two variables},
  booktitle={Multivariate Approximation Theory}, publisher={Birkhauser}, pages={396--412}, year={1979}
}

@article{schumaker1984,
  author={Schumaker, Larry L.},
  title={Bounds on the dimension of spaces of multivariate piecewise polynomials},
  journal={Rocky Mountain Journal of Mathematics}, volume={14}, number={1}, pages={251--264}, year={1984}
}

@article{morgan_scott1975,
  author={Morgan, John and Scott, Ridgway},
  title={A nodal basis for C1 piecewise polynomials of degree n >= 5},
  journal={Mathematics of Computation}, volume={29}, number={131}, pages={736--740}, year={1975}, doi={10.2307/2005337}
}

@article{hong1991,
  author={Hong, Dae-Heui},
  title={Spaces of bivariate splines over a triangulation},
  journal={Approximation Theory and its Applications}, volume={7}, number={1}, pages={56--75}, year={1991}
}

@article{schenck_stillman1997a,
  author={Schenck, Hal and Stillman, Michael},
  title={A family of ideals of minimal regularity and the Hilbert series of {$C^r(\Delta)$}},
  journal={Advances in Applied Mathematics}, volume={19}, number={2}, pages={169--182}, year={1997}, doi={10.1006/aama.1997.0533}
}

@article{schenck_stillman1997b,
  author={Schenck, Hal and Stillman, Michael},
  title={Local cohomology of bivariate splines},
  journal={Journal of Pure and Applied Algebra}, volume={117/118}, pages={535--548}, year={1997}, doi={10.1016/S0022-4049(97)00023-3}
}

@article{schenck_stiller2002,
  author={Schenck, Hal and Stiller, Peter},
  title={Cohomology vanishing and a problem in approximation theory},
  journal={Manuscripta Mathematica}, volume={107}, pages={43--58}, year={2002}, doi={10.1007/s00229-001-0219-1}
}

@article{rose1995,
  author={Rose, Lauren L.},
  title={Combinatorial invariants of piecewise polynomials},
  journal={Advances in Mathematics}, volume={116}, number={1}, pages={34--45}, year={1995}, doi={10.1006/aima.1995.1066}
}

@article{rose2004,
  author={Rose, Lauren L.},
  title={Graphs, syzygies and multivariate splines},
  journal={Discrete and Computational Geometry}, volume={32}, pages={623--637}, year={2004}, doi={10.1007/s00454-004-1129-8}
}

@article{yuzvinsky1992,
  author={Yuzvinsky, Sergey},
  title={Modules of splines on polyhedral complexes},
  journal={Mathematische Zeitschrift}, volume={210}, pages={245--254}, year={1992}, doi={10.1007/BF02571442}
}

@article{dipasquale2012,
  author={DiPasquale, Michael},
  title={Shellability and freeness of continuous splines},
  journal={Journal of Pure and Applied Algebra}, volume={216}, number={11}, pages={2519--2523}, year={2012}, doi={10.1016/j.jpaa.2012.03.009}
}

@article{dipasquale2014,
  author={DiPasquale, Michael},
  title={Lattice-supported splines on polytopal complexes},
  journal={Advances in Applied Mathematics}, volume={55}, pages={1--21}, year={2014}, doi={10.1016/j.aam.2014.01.001}
}

@article{schenck1997spectral,
  author={Schenck, Hal},
  title={A spectral sequence for splines},
  journal={Advances in Applied Mathematics}, volume={19}, number={2}, pages={183--199}, year={1997}, doi={10.1006/aama.1997.0534}
}

@book{lai_schumaker2007,
  author={Lai, Ming-Jun and Schumaker, Larry L.},
  title={Spline Functions on Triangulations},
  publisher={Cambridge University Press}, year={2007}, doi={10.1017/CBO9780511721341}
}

@book{deboor2001,
  author={de Boor, Carl},
  title={A Practical Guide to Splines},
  edition={Revised}, publisher={Springer}, year={2001}, doi={10.1007/978-1-4612-6333-3}
}

@book{cox_little_oshea2015,
  author={Cox, David A. and Little, John and O'Shea, Donal},
  title={Ideals, Varieties, and Algorithms},
  edition={Fourth}, publisher={Springer}, year={2015}, doi={10.1007/978-3-319-16721-3}
}

@book{eisenbud1995,
  author={Eisenbud, David},
  title={Commutative Algebra with a View Toward Algebraic Geometry},
  publisher={Springer}, year={1995}, doi={10.1007/978-1-4612-5355-9}
}

@book{hartshorne1977,
  author={Hartshorne, Robin},
  title={Algebraic Geometry}, publisher={Springer}, year={1977}
}

@book{weibel1994,
  author={Weibel, Charles A.},
  title={An Introduction to Homological Algebra},
  publisher={Cambridge University Press}, year={1994}, doi={10.1017/CBO9781139644136}
}

@book{bredon1997,
  author={Bredon, Glen E.},
  title={Sheaf Theory}, edition={Second}, publisher={Springer}, year={1997}, doi={10.1007/978-1-4612-0647-7}
}

@article{christiansen2010,
  author={Christiansen, Steen},
  title={Elements finis mixtes minimaux sur les polyedres},
  journal={Comptes Rendus Mathematique}, volume={348}, number={3--4}, pages={217--221}, year={2010}, doi={10.1016/j.crma.2009.12.010}
}

@article{christiansen_gillette2016,
  author={Christiansen, Steen and Gillette, Andrew},
  title={Constructions of some minimal finite element systems},
  journal={ESAIM: Mathematical Modelling and Numerical Analysis}, volume={50}, number={3}, pages={833--850}, year={2016}, doi={10.1051/m2an/2015063}
}

@article{curry2018,
  author={Curry, Justin},
  title={Sheaves, cosheaves and applications},
  journal={Journal of Pure and Applied Algebra}, volume={222}, number={4}, pages={966--993}, year={2018}, doi={10.1016/j.jpaa.2017.09.007}
}

@misc{wudeng2026cubic,
  url = {https://arxiv.org/abs/2609.02424},
  author={Wu, Xinyu and Deng, Jiansong},
  title={Geometry-dependent rank defect in {$C^1$} cubic spline space},
  year={2026}, eprint={2609.02424}, archivePrefix={arXiv}
}

@misc{yuan2026sheaf,
  url = {https://arxiv.org/abs/2612.40462},
  author={Yuan, Beihui},
  title={A sheaf theory framework for spline spaces},
  year={2026}, eprint={2612.40462}, archivePrefix={arXiv}
}
\end{document}